\documentclass[reqno]{amsart}
\usepackage{amsmath,amssymb,amsfonts,mathtools}
\numberwithin{equation}{section}
\newtheorem{thm}{Theorem}[section]
\newtheorem{lem}[thm]{Lemma}
\newtheorem{prop}[thm]{Proposition}
\newtheorem{cor}[thm]{Corollary}
\theoremstyle{definition}

\newtheorem{rem}[thm]{Remark}

\newcommand{\D}{\mathbb D}\newcommand{\T}{\mathbb T}\newcommand{\C}{\mathbb C}\newcommand{\G}{\mathbb G_E}\newcommand{\N}{\mathbb N_0}
\newcommand{\GE}{\Gamma_E}
\title[Toeplitz operators and rational dilation]{Brown--Halmos characterization of Toeplitz operators and failure of rational dilation on a generalized tetrablock}
\author{Aparna Gupta, \, Shubhankar Mandal, \, Avijit Pal, \ and \, Bhaskar Paul}
\address[A. Gupta] {Department of Mathematics, IIT Bhilai, 6th Lane Road, Jevra, Chhattisgarh 491002}
	\email{A. Gupta:aparnagupta@iitbhilai.ac.in}
	
\address[S. Mandal]{Department of Mathematics, IIT Bhilai, 6th Lane Road, Jevra, Chhattisgarh 491002}
\email{S. Mandal:shubhankarm@iitbhilai.ac.in}

\address[A. Pal]{Department of Mathematics, IIT Bhilai, 6th Lane Road, Jevra, Chhattisgarh 491002 }
\email{A. Pal:avijit@iitbhilai.ac.in}
\address[B. Paul]{Department of Mathematics, IIT Bhilai, 6th Lane Road, Jevra, Chhattisgarh 491002}
	\email{B. Paul:bhaskarpaul@iitbhilai.ac.in} 
\begin{document}
\begin{abstract}
We investigate the operator theory of the seven-dimensional generalized tetrablock associated with three scalar diagonal uncertainty blocks. Complementary-coordinate reflection identities on its distinguished boundary yield a Hardy space model and a Brown--Halmos characterization of Toeplitz operators with essentially bounded symbols. The symbol correspondence is a unital complete order isomorphism onto the Toeplitz operator system and remains completely isometric modulo compact operators. We determine the wandering-space multigrading of the highest coordinate multiplier, obtain a linear operator-valued polynomial model whose boundary fibres are generalized tetrablock unitaries, and establish a matrix-valued essential norm formula. In contrast to the normal extension of this canonical multiplication tuple, rational dilation fails for general contractions associated with the domain. A polynomial retract onto the tridisc produces an explicit four-dimensional counterexample, with a matrix polynomial of size two witnessing the failure of complete contractivity.
\end{abstract}
\maketitle
\section{Introduction}
The interplay between spectral sets, normal dilations and multiplication operators on spaces of holomorphic functions is a central theme of multivariable operator theory. Domains arising from structured singular values provide a setting in which the geometry of the distinguished boundary can be translated into algebraic relations among operators. The present article concerns the generalized tetrablock associated with the diagonal structure $E(3;3;1,1,1)$.
The structured singular value originates in robust control \cite{Doyle}; the geometry of the tetrablock and its generalizations is developed in \cite{AWY,Zapalowski}. The spectral-set approach to the symmetrized bidisc and tetrablock is represented by \cite{AY,BT}. Related investigations of fundamental operators and conditional dilations for symmetrized polydiscs and generalized tetrablocks appear in \cite{AP2022,MP2025,KPPspectral,KPPcanonical,PPnecessary}. These works provide the operator-theoretic background for the present investigation.\par The classical theorem of Brown and Halmos \cite{BH} characterizes Toeplitz operators on the Hardy space of the disc by invariance under compression by the unilateral shift. For the symmetrized bidisc, a corresponding theory was developed in \cite{BDS,BDSadd}. For the ordinary tetrablock, Jain, Kumar, Mal and Pramanick \cite{JKMP} obtained a characterization involving the highest coordinate multiplier and two complementary-coordinate relations. Our approach to the seven-dimensional domain uses its six complementary-coordinate relations and a boundary measure constructed from analytic discs. This measure is specified explicitly; we do not assert that it is canonical. The resulting polynomial closure admits a faithful holomorphic realization, and its multigrading gives a concrete description of the shift multiplicity and reproducing kernel.
The classical dilation theorem of And\^o \cite{Ando} for pairs of commuting contractions contrasts with the situation in three variables. The connection between complete spectral sets and normal dilations belongs to the framework of completely contractive representations \cite{Arveson,Paulsen}. A different question is whether every commuting tuple having the closed domain as a spectral set admits a normal dilation. Parrott's example \cite{Parrott} shows that the corresponding assertion fails for the tridisc. The polynomial retract constructed below transports a concrete matrix norm obstruction to the generalized tetrablock. The existence of a normal extension for the Hardy coordinate tuple is therefore not a universal dilation theorem. This distinction is important in view of the subtleties of rational dilation on the ordinary tetrablock discussed in \cite{BS}.
The companion article \cite{GeometryCompanion} develops the boundary geometry, intrinsic distances, Hardy-space construction and Szeg\H{o} and Bergman kernels. Here we recall only the data needed for the operator theory. The two articles have distinct objectives: the present work establishes the Toeplitz characterization and the obstruction to rational dilation.

Section~\ref{sec:boundary-data} recalls the boundary and Hardy-space results from the companion article. Section~\ref{sec:BH} proves the Brown--Halmos characterization and develops the norm, order and shift-model consequences. Section~\ref{sec:poly-retract} constructs the polynomial tridisc retract, Section~\ref{sec:obstruction} gives the explicit matrix norm obstruction, and Section~\ref{sec:failure} transfers it to the generalized tetrablock. 
Let $I=\{1,2,3\}$ and write
\[
\mathbf x=(x_1,x_2,x_3,x_{12},x_{13},x_{23},t),\qquad x_I=t,\quad x_\varnothing=1.
\]
For $\mathbf z\in\C^3$, put $z_J=\prod_{j\in J}z_j$ and
\begin{align*}
R_{\mathbf x}(\mathbf z)&=\sum_{J\subseteq I}(-1)^{|J|}x_Jz_J\\
&=1-x_1z_1-x_2z_2-x_3z_3+x_{12}z_1z_2+x_{13}z_1z_3+x_{23}z_2z_3-tz_1z_2z_3.
\end{align*}
We use the coefficient-domain description
\[
\G=\{\mathbf x:R_{\mathbf x}(\mathbf z)\ne0\ \text{for all }\mathbf z\in\overline\D^3\},\qquad \GE=\overline{\G}.
\]
This is the generalized tetrablock for the diagonal structure $E(3;3;1,1,1)$, expressed in principal-minor coordinates. For completeness, the identification follows from the determinant expansion and the following realization argument. Given the coordinates, choose diagonal entries $a_i=x_i$ and prescribe the pair products $b_{ij}=a_i a_j-x_{ij}$. The sum of the two directed three-cycle products must equal
\[
c=t-a_1a_2a_3+a_1b_{23}+a_2b_{13}+a_3b_{12}.
\]
Put $B=b_{12}b_{13}b_{23}$. If $B\ne0$ or $c\ne0$, choose a nonzero root $u$ of $u^2-cu+B=0$. Choose nonzero forward entries $a_{12},a_{23},a_{31}$ with product $u$, and define the reverse entries by the prescribed pair products. Their cycle product is $B/u$, so the determinant is $t$. If $B=c=0$, set both entries of a pair with zero pair product to zero and choose the remaining pairs with their prescribed products. Both cycles then vanish. Thus every coefficient tuple is realizable. The determinant of $I-A\operatorname{diag}(z_1,z_2,z_3)$ is exactly $R_{\mathbf x}$; the structured singular value condition $\mu_E(A)<1$ is equivalent to its nonvanishing on the closed tridisc.

For a compact set $K\subset\C^d$, write $\mathcal R(K)$ for rational functions with no poles on $K$ (represented by quotients with denominator nonzero on $K$). A commuting tuple $\mathbf S$ has $K$ as a spectral set if its Taylor joint spectrum \cite{Taylor} is contained in $K$ and
\[\|r(\mathbf S)\|\le\sup_{\mathbf x\in K}|r(\mathbf x)|,\qquad r\in\mathcal R(K).\]
It is a complete spectral set if the corresponding inequality holds for every matrix $[r_{ij}]$ of such functions, with the usual operator matrix norm. A commuting normal dilation with joint spectrum in $K$ implies complete spectrality by the matrix-valued spectral theorem and compression.
\section{Boundary and Hardy-space preliminaries}\label{sec:boundary-data}
For background on uniform algebras, Hardy spaces on polydiscs, Haar integration and reproducing kernels, see \cite{Gamelin,Rudin,Folland,Aronszajn}. We recall the function-theoretic results established in the companion article \cite{GeometryCompanion}.
The closure $\GE$ consists of the coefficient tuples for which $R_{\mathbf x}$ is nonvanishing on $\D^3$. The domain is bounded, and $|x_J|\leq1$ on $\GE$. The weighted action $L_{\boldsymbol\omega}(\mathbf x)_J=\boldsymbol\omega_Jx_J$, where $\boldsymbol\omega_J=\prod_{j\in J}\omega_j$, preserves $\GE$ for $\boldsymbol\omega\in\overline\D^3$ and acts by automorphisms on $\G$ for $\boldsymbol\omega\in\T^3$. Its distinguished boundary is
\[
K=b\G=\{\mathbf x\in\GE:|t|=1\},\qquad x_J=t\overline{x_{I\setminus J}}\quad(\mathbf x\in K).
\]
For each $\mathbf x\in\G$, the analytic disc
\[
 f_{\mathbf x}(\lambda)_J=\frac{x_J+\lambda\overline{x_{I\setminus J}}}{1+\lambda\bar t},\qquad \varnothing\ne J\subseteq I,
\]
passes through $\mathbf x$ at zero, maps $\D$ into $\G$, and maps $\T$ into $K$.
Use the boundary measure of \cite[Section 5]{GeometryCompanion}: with $\nu$ normalized volume and $m$ normalized circle measure, let $\mu_0$ be the pushforward of $\nu\otimes m$ by $(\mathbf x,\lambda)\mapsto f_{\mathbf x}(\lambda)$. Let $\mu_1$ be its torus average and $\mu_2$ the torus average of $\sum_{n\ge1}2^{-n}\delta_{a_n}$ for a countable dense sequence $(a_n)$ in $K$. Fix the same choice of sequence when comparing the two articles. Set $\mu=(\mu_1+\mu_2)/2$ and $H^2_\mu=\overline{\C[x]}^{L^2(\mu)}$. This invariant probability measure has full support and satisfies
\[
\int_{\G}|p|^2d\nu\leq2\int_{K}|p|^2d\mu
\]
for every polynomial $p$. The polynomial closure has an injective holomorphic realization with bounded point evaluations.
For $\alpha\in\N^7$ write $d(\alpha)=\sum_J\alpha_J\mathbf1_J$, $\mathcal I_m=\{\alpha:d(\alpha)=m\}$, and let $p_m$ be the row of corresponding monomials. By \cite[Section 6]{GeometryCompanion},
\[
H^2_\mu=\bigoplus_{m\in\N^3}\mathcal H_m,\qquad \mathcal H_m=\operatorname{span}\{x^\alpha:\alpha\in\mathcal I_m\}.
\]
Writing $N_m=\dim\mathcal H_m$, the Hilbert series is
\[
\sum_{m\in\N^3}N_m\mathbf z^m=\prod_{\varnothing\ne J\subseteq I}(1-z_J)^{-1}.
\]
The positive definite matrices $A_m=\int_{K}p_m^*p_m\,d\mu$ give the Szeg\H{o} kernel $$S_\mu(\mathbf x,\mathbf y)=\sum_m p_m(\mathbf x)A_m^{-1}p_m(\mathbf y)^*,$$ with absolute and locally uniform convergence. These facts will be used to derive the wandering-space structure and the operator model below.

\section{A Brown--Halmos theorem}\label{sec:BH}
Let $S_J=M_{x_J}|_{H^2_\mu}$ and $V=S_I$. On $L^2(\mu)$ let $U=M_t$ and $N_J=M_{x_J}$. The reflection identities imply $N_J=N_{I\setminus J}^*U$; $U$ is unitary and $V$ is an isometry. The commuting normal tuple $(N_J)$ has joint spectrum $K$ by full support of $\mu$, and its restriction to the invariant Hardy space is the canonical $\GE$-isometry.
The following lemma identifies the ambient multiplication space as the minimal unitary extension and establishes the shift property needed for the essential norm calculation.
\begin{lem}\label{minimal}
The unitary $U$ is a minimal unitary extension of $V$; that is, $\overline{\bigcup_{n\ge0}U^{-n}H^2_\mu}=L^2(\mu)$. Moreover $V$ is pure.
\end{lem}
\begin{proof}
On $K$, $\bar x_J=t^{-1}x_{I\setminus J}$ and $\bar t=t^{-1}$. Thus the union contains every polynomial in the coordinates and their conjugates. Stone--Weierstrass gives density in $C(K)$ and hence in $L^2(\mu)$. Multiplication by $t$ shifts weights by $(1,1,1)$, so a vector in every $V^nH^2_\mu$ has all weight projections zero. This proves purity.
\end{proof}
For $\varphi\in L^\infty(\mu)$ define $T_\varphi=P_{H^2_\mu}M_\varphi|_{H^2_\mu}$.
The complementary-coordinate relations now provide a complete characterization of the Toeplitz compressions. The key step is to lift an operator satisfying these relations to a multiplication operator on the ambient space.
\begin{thm}\label{BH}
A bounded operator $T$ on $H^2_\mu$ is a Toeplitz operator if and only if
\begin{align*}
 V^*TV&=T,\\
 S_{I\setminus J}^*TV&=TS_J\qquad(\varnothing\ne J\subsetneq I).
\end{align*}
The symbol is unique and $\|T_\varphi\|=\|\varphi\|_\infty$.
\end{thm}
\begin{proof}
For a multiplication symbol, the identities follow by compression from $U^*M_\varphi U=M_\varphi$ and $N_{I\setminus J}^*M_\varphi U=M_\varphi N_J$. Conversely, on the dense union in Lemma \ref{minimal}, define a sesquilinear form by
\[ b(U^{-n}h,U^{-n}k)=\langle Th,k\rangle,\]
where the inner product is linear in the first variable. A common $n$ can always be chosen. The first identity ensures independence of $n$ and the bound $|b(f,g)|\le\|T\|\|f\|\|g\|$. Hence it defines an operator $A$ on $L^2(\mu)$ with $\|A\|\le\|T\|$, compression $T$, and $AU=UA$ by invariance of the form.

For $f=U^{-n}h,g=U^{-n}k$, the second identity gives
\begin{align*}
\langle N_{I\setminus J}^*AUf,g\rangle
 &=\langle TVh,S_{I\setminus J}k\rangle\\
 &=\langle TS_Jh,k\rangle=\langle AN_Jf,g\rangle.
\end{align*}
Thus $N_JA=AN_J$, using $AU=UA$ and reflection. Applying the same argument to the complementary index and using $U^{-1}$ shows commutation with $N_J^*$ as well. Consequently $A$ commutes with multiplication by all continuous functions, and by bounded measurable functions via strong approximation. Indeed, regularity of the finite Borel measure gives continuous approximants to each characteristic function, bounded between zero and one and converging in $L^2(\mu)$. Their multiplication operators converge strongly, first on bounded vectors and then on all of $L^2(\mu)$ by uniform boundedness. Simple-function approximation gives the assertion for bounded measurable functions. Put $\varphi=A1$. For measurable sets $B$, $A1_B=1_B\varphi$, giving $\int_B|\varphi|^2d\mu\le\|A\|^2\mu(B)$. Hence $\varphi\in L^\infty$ and $A=M_\varphi$ by density of simple functions. Compression gives $T=T_\varphi$. The dense-union form uniquely determines $A$ and hence the symbol. The norm bound in both directions proves the equality.
\end{proof}
As a consequence of the above theorem, we prove the following corollary.
\begin{cor}
The only compact Toeplitz operator on $H^2_\mu$ is zero.
\end{cor}
\begin{proof}
Purity implies $V^nh\to0$ weakly. If $T$ is compact, then $\|TV^nh\|\to0$. The first Brown--Halmos identity gives $\|Th\|=\|V^{*n}TV^nh\|\le\|TV^nh\|$, proving the claim.
\end{proof}
\subsection{Shift structure and further consequences}
We now invoke the classical Wold decomposition (see \cite{SNF}).
By the purity established in Lemma \ref{minimal}, the isometry
admits a unilateral shift representation. Exploiting the
multigrading of the underlying Hardy space, we identify the
associated wandering subspace and thereby obtain an explicit
description of the shift multiplicity.
\begin{prop}\label{prop:wandering-space}
Let $\mathcal W=H^2_\mu\ominus VH^2_\mu$ and $\mathbf e=(1,1,1)$. With $\mathcal H_m=\{0\}$ for negative indices,
\[\mathcal W=\bigoplus_{m\in\N^3}(\mathcal H_m\ominus t\mathcal H_{m-\mathbf e}),\qquad H^2_\mu=\bigoplus_{n\ge0}V^n\mathcal W.\]
The dimension of the $m$th wandering component is $N_m-N_{m-\mathbf e}$. In particular, $V$ is a unilateral shift of infinite multiplicity.
\end{prop}
\begin{proof}
Multiplication by $t$ is an isometry and shifts every weight by $\mathbf e$. Taking orthogonal complements in the weight decomposition gives the first identity and the dimension formula. The second identity is the Wold decomposition for the pure isometry $V$. The mutually orthogonal nonzero spaces $\mathcal H_{(k,0,0)}=\C x_1^k$, $k\ge0$, belong to $\mathcal W$, proving infinite multiplicity. The unitary equivalence with the vector-valued shift is given by $\sum V^nw_n\mapsto\sum z^nw_n$.
\end{proof}

The norm identity in Theorem \ref{BH} can be strengthened to an essential norm identity, showing that compact perturbations cannot decrease the norm of a Toeplitz operator.
\begin{thm}\label{thm:essential-norm}
For every $\varphi\in L^\infty(\mu)$,
\[\|T_\varphi\|_{\mathrm{ess}}=\|T_\varphi\|=\|\varphi\|_\infty.\]
\end{thm}
\begin{proof}
For any compact operator $C$ and $h\in H^2_\mu$, purity gives $V^nh\to0$ weakly and hence $CV^nh\to0$ in norm. By Theorem \ref{BH},
\[\|T_\varphi h\|\le\|T_\varphi-C\|\|h\|+\|CV^nh\|.\]
Passing to the limit and taking the supremum over unit vectors gives $\|T_\varphi\|\le\|T_\varphi-C\|$. Taking the infimum over compact $C$ proves the assertion.
\end{proof}

The canonical lifting also preserves positivity, a property not shared by arbitrary compressions.
\begin{prop}\label{prop:positive-Toeplitz}
The map $\varphi\mapsto T_\varphi$ is an isometric linear bijection onto the norm-closed space of Toeplitz operators. Moreover $T_\varphi^*=T_{\bar\varphi}$, and $T_\varphi\ge0$ if and only if $\varphi\ge0$ almost everywhere. Self-adjointness is equivalent to the symbol being real almost everywhere.
\end{prop}
\begin{proof}
Linearity and the adjoint identity follow from compression. Theorem \ref{BH} gives injectivity and isometry, and completeness gives closedness. Positivity of the symbol implies positivity of the compression. Conversely, for $f=U^{-n}h$ one has $\langle M_\varphi f,f\rangle=\langle T_\varphi h,h\rangle\ge0$. Lemma \ref{minimal} gives density of such vectors, so $M_\varphi\ge0$, which implies positivity of the symbol. The adjoint identity and uniqueness give the self-adjointness assertion.
\end{proof}

Finally, symbols preserving the Hardy space give exact product identities without requiring the product of two arbitrary Toeplitz operators to be Toeplitz.
\begin{prop}\label{prop:analytic-products}
If $\psi\in L^\infty(\mu)$ satisfies $M_\psi H^2_\mu\subseteq H^2_\mu$, then for every $\varphi\in L^\infty(\mu)$,
\[T_\varphi T_\psi=T_{\varphi\psi},\qquad T_{\bar\psi}T_\varphi=T_{\bar\psi\varphi}.\]
In particular $T_\varphi S_J=T_{\varphi x_J}$ and $S_J^*T_\varphi=T_{\bar x_J\varphi}$.
\end{prop}
\begin{proof}
The invariance assumption gives $T_\psi=M_\psi|_{H^2_\mu}$. The first identity follows by compression of the product of multiplication operators. Applying it to $\bar\varphi$ and taking adjoints gives the second. Coordinate functions preserve the polynomial closure, proving the last assertions.
\end{proof}

\subsection{Matrix symbols and the functional model}
The minimality of the unitary extension also controls matrix-valued compressions. This strengthens the scalar norm identity without requiring any multiplicative property of the Toeplitz symbol map.
\begin{cor}\label{complete}
For $r\geq1$ and $\boldsymbol\varphi=[\varphi_{ij}]\in M_r(L^\infty(\mu))$, one has
\[
\|[T_{\varphi_{ij}}]\|=\operatorname*{ess\,sup}_{\mathbf x\in K}\|\boldsymbol\varphi(\mathbf x)\|.
\]
Moreover, $[T_{\varphi_{ij}}]\geq0$ if and only if $\boldsymbol\varphi\geq0$ almost everywhere. The symbol map is a unital complete isometry and a complete order isomorphism onto its range.
\end{cor}
\begin{proof}
Write $\mathcal H=H^2_\mu$, $\mathcal L=L^2(\mu)$ and let $A=M_{\boldsymbol\varphi}$ on $\mathcal L\otimes\C^r$. Its compression is $T=[T_{\varphi_{ij}}]$. By Lemma \ref{minimal}, the increasing union of $(U\otimes I_r)^{-n}(\mathcal H\otimes\C^r)$ is dense. For vectors $f,g$ in this union choose a common $n$ and write $f=(U\otimes I_r)^{-n}h$, $g=(U\otimes I_r)^{-n}k$. Since $A$ commutes with $U\otimes I_r$, we have $\langle Af,g\rangle=\langle Th,k\rangle$. Consequently $\|A\|\leq\|T\|$, while compression gives the reverse inequality. The norm of a matrix multiplication operator is the essential supremum of the pointwise matrix norms. Taking $f=g$ in the same identity proves positivity of $A$ whenever $T\geq0$; the converse follows by compression. Positivity of $A$ is equivalent to pointwise positivity almost everywhere (test on characteristic functions times vectors from a countable dense subset of $\C^r$).
\end{proof}

The range of the symbol correspondence is the operator system
\[
\mathfrak T_\mu=\{T\in\mathcal B(H^2_\mu): V^*TV=T,\quad
S_{I\setminus J}^*TV=TS_J\ (\varnothing\ne J\subsetneq I)\}.
\]
Indeed, Theorem~\ref{BH} identifies this range, and compression preserves the identity and adjoints. Corollary~\ref{complete} identifies it completely isometrically and completely order isomorphically with $L^\infty(\mu)$, without asserting that it is closed under multiplication.

\begin{cor}\label{matrixessential}
For $r\ge1$ and $\boldsymbol\varphi=[\varphi_{ij}]\in M_r(L^\infty(\mu))$,
\[
\|[T_{\varphi_{ij}}]\|_{\rm ess}=\|[T_{\varphi_{ij}}]\|
=\operatorname*{ess\,sup}_{\mathbf x\in K}\|\boldsymbol\varphi(\mathbf x)\|.
\]
Consequently the symbol correspondence followed by the Calkin quotient is a unital complete isometry.
\end{cor}
\begin{proof}
Set $V_r=V\otimes I_r$ and $T=[T_{\varphi_{ij}}]$, using the natural identification with the direct sum of $r$ copies of the Hardy space. The isometry $V_r$ is pure and $V_r^{*n}TV_r^n=T$. For any compact $C$ on this direct sum and any vector $h$,
\[
\|Th\|\le\|T-C\|\|h\|+\|CV_r^nh\|.
\]
The last term tends to zero by purity and compactness. Taking the supremum over unit vectors and the infimum over compact $C$ proves the essential norm identity, by Corollary~\ref{complete}. The final assertion follows from the canonical identification of the matrix algebra over the Calkin algebra with the Calkin algebra of the finite direct sum.
\end{proof}

The homogeneous wandering spaces have a generating function obtained by removing the contribution of the highest coordinate from the full Hilbert series.
\begin{cor}\label{wanderingseries}
Put $\mathcal W_m=\mathcal H_m\ominus t\mathcal H_{m-\mathbf e}$. Then
\[
\sum_{m\in\N^3}\dim\mathcal W_m\,\mathbf z^m=\prod_{\varnothing\ne J\subsetneq I}(1-z_J)^{-1}.
\]
\end{cor}
\begin{proof}
By Proposition \ref{prop:wandering-space}, the coefficient is $N_m-N_{m-\mathbf e}$, with negative indices interpreted as zero. Thus the generating function is $(1-z_I)\sum_m N_m\mathbf z^m$. The Hilbert series recalled in Section~\ref{sec:boundary-data} gives the formula by cancellation.
\end{proof}

The Wold representation of the highest coordinate multiplier imposes a particularly simple form on all six remaining multipliers. Their symbols are determined by compressions to the wandering space.
\begin{thm}\label{woldmodel}
Let $\mathcal U:H^2_\mu\to H^2_{\mathcal W}(\D)$ be the Wold unitary of Proposition \ref{prop:wandering-space}. Put $A_J=P_{\mathcal W}S_J|_{\mathcal W}$ for nonempty proper $J\subsetneq I$. Then
\[
\mathcal U V\mathcal U^*=M_z,\qquad \mathcal U S_J\mathcal U^*=M_{\Phi_J},\qquad \Phi_J(z)=A_J+zA_{I\setminus J}^*.
\]
The symbols commute pointwise and $\|\Phi_J(z)\|\leq1$ for $z\in\D$.
\end{thm}
\begin{proof}
The boundary reflection identities and invariance of the Hardy space under coordinate multiplication imply $S_J=S_{I\setminus J}^*V$. Each $S_J$ commutes with $V$. In the Wold representation, an operator commuting with $M_z$ is multiplication by a bounded analytic operator-valued function: its action on constant vectors determines its Taylor coefficients, and commutation determines its action on all vector polynomials. Boundedness of the symbol follows by applying the adjoint to scalar Hardy kernel vectors tensored with vectors of $\mathcal W$. Write $\Phi_J(z)=\sum_{n\geq0}C_{J,n}z^n$, so $C_{J,0}=A_J$. The reflection relation becomes $M_{\Phi_J}=M_{\Phi_{I\setminus J}}^*M_z$. Applied to a constant vector $w$, the right-hand side equals $C_{I\setminus J,1}^*w+zA_{I\setminus J}^*w$. Comparing constant coefficients and all higher coefficients proves the formula. Commutation follows from that of the original multipliers. Finally $\|M_{\Phi_J}\|=\|S_J\|\leq1$, since $|x_J|\leq1$ on $K$, and the reproducing kernel estimate gives the pointwise bound.
\end{proof}

The polynomial symbols also describe the normal extension of the canonical multiplication tuple, not merely its analytic restriction.
\begin{thm}\label{boundarymodel}
For every $\zeta\in\T$, the commuting tuple
\[
(\Phi_1(\zeta),\Phi_2(\zeta),\Phi_3(\zeta),\Phi_{12}(\zeta),
\Phi_{13}(\zeta),\Phi_{23}(\zeta),\zeta I_{\mathcal W})
\]
is a $\GE$-unitary, that is, a commuting normal tuple with joint spectrum in $K$.
\end{thm}
\begin{proof}
By Lemma~\ref{minimal}, the Wold unitary extends to a unitary from $L^2(\mu)$ onto $L^2_{\mathcal W}(\T)$ intertwining $U$ with the bilateral shift $M_z$. Explicitly, on $U^{-n}h$ it is given by $z^{-n}\mathcal U h$; minimality and the density of vector Laurent polynomials give the extension. Since $N_J$ commutes with $U$ and restricts to $S_J$, this unitary intertwines $N_J$ with $M_{\Phi_J}$ on the dense union and hence everywhere.
The multiplication tuple is commuting and normal. Its commutators with the adjoints therefore vanish almost everywhere, and norm continuity of the polynomial symbols gives their vanishing at every $\zeta\in\T$. Likewise, for each polynomial $p$, the norm of the continuous operator-valued multiplication symbol is its supremum norm, whence
\[
\|p((\Phi_J(\zeta))_{J\subsetneq I,\,J\ne\varnothing},\zeta I)\|
\le\sup_{\mathbf x\in K}|p(\mathbf x)|.
\]
The set $\GE$ is polynomially convex: if $\mathbf a\notin\GE$, choose $\mathbf w\in\D^3$ with $R_{\mathbf a}(\mathbf w)=0$. The affine polynomial $q(\mathbf x)=R_{\mathbf x}(\mathbf w)$ has no zeros on $\GE$. More specifically, the roots of $\lambda\mapsto R_{\mathbf x}(\lambda\mathbf w)$ have modulus at least $1/\max_i|w_i|>1$ for $\mathbf x\in\GE$. The power sums of the three reciprocal roots (including zeros for missing degrees) are polynomials in $\mathbf x$ by Newton's identities, and are bounded on $\GE$ by $3(\max_i|w_i|)^k$ in degree $k$. At $\mathbf a$ one reciprocal root equals $1$; the power sums cannot tend to zero exponentially, since their generating function $\sum_j \rho_j z/(1-\rho_j z)$ has a pole at $z=1$ (equal nonzero roots contribute with positive multiplicities). Thus some power sum separates $\mathbf a$ from $\GE$. This proves polynomial convexity.
By the joint spectral theorem the displayed polynomial inequality places the joint spectrum of the fibre tuple in the polynomial hull of $K$, hence in $\GE$. Its last coordinate is $\zeta$, so the boundary characterization places its spectrum in $K$.
\end{proof}

Comparing coefficients in the commutation relations gives a finite system of algebraic identities for the compressed operators.
\begin{cor}
For nonempty proper subsets $J,L$ of $I$,
\begin{align*}
[A_J,A_L]&=0,\\
[A_{I\setminus J}^*,A_{I\setminus L}^*]&=0,\\
[A_J,A_{I\setminus L}^*]&=[A_L,A_{I\setminus J}^*].
\end{align*}
\end{cor}
\begin{proof}
Expand $[\Phi_J(z),\Phi_L(z)]=0$ and compare the constant, linear and quadratic coefficients.
\end{proof}

The wandering-space representation has a corresponding reproducing kernel identity, linking the operator model to the analytic structure of the Hardy space.
\begin{prop}\label{wanderingkernel}
The reproducing kernel $K_{\mathcal W}$ of $\mathcal W$ satisfies
\[
K_{\mathcal W}(\mathbf x,\mathbf y)=(1-t(\mathbf x)\overline{t(\mathbf y)})S_\mu(\mathbf x,\mathbf y).
\]
In particular, the right-hand side is a positive semidefinite kernel.
\end{prop}
\begin{proof}
Since $V$ is an isometry, $P_{\mathcal W}=I-VV^*$. For the reproducing vector $S_{\mathbf y}=S_\mu(\cdot,\mathbf y)$, the reproducing identity gives $V^*S_{\mathbf y}=\overline{t(\mathbf y)}S_{\mathbf y}$. The reproducing vector of the closed subspace $\mathcal W$ is $P_{\mathcal W}S_{\mathbf y}$. Evaluating this vector at $\mathbf x$ gives the formula. Positivity follows from the reproducing kernel property.
\end{proof}
\begin{rem}
The Brown--Halmos characterization and the complete isometry require only a finite nonzero positive Borel measure on the distinguished boundary and its polynomial closure. The minimality proof uses reflection and Stone--Weierstrass, not torus invariance. Purity and the homogeneous model above use the additional properties of the measure constructed in the companion article.
\end{rem}
\section{A polynomial retract of the generalized tetrablock}\label{sec:poly-retract}
The first three coordinates give a natural projection onto the tridisc. The multiplicative embedding supplies a right inverse and, importantly, both maps are polynomial on the ambient spaces.
\begin{prop}\label{retract}
Define $\pi:\C^7\to\C^3$ and $j:\C^3\to\C^7$ by
\begin{align*}
\pi(\mathbf x)&=(x_1,x_2,x_3),\\
j(\mathbf a)&=(a_1,a_2,a_3,a_1a_2,a_1a_3,a_2a_3,a_1a_2a_3).
\end{align*}
Then $\pi(\G)=\D^3$, $j(\D^3)\subset\G$, $\pi(\GE)=\overline\D^3$, $j(\overline\D^3)\subset\GE$, and $\pi\circ j=\operatorname{id}$. In particular, $\overline\D^3$ is a polynomial retract of $\GE$.
\end{prop}
\begin{proof}
Setting all but the $i$th variable equal to zero gives $R_{\mathbf x}=1-x_i z_i$. Nonvanishing on the closed disc forces $|x_i|<1$. Conversely,
\[R_{j(\mathbf a)}(\mathbf z)=\prod_{i=1}^3(1-a_i z_i).\]
If $\mathbf a\in\D^3$, each factor is nonzero on $\overline\D^3$, so $j(\mathbf a)\in\G$. The identity $\pi j=\operatorname{id}$ is immediate. The closed-set assertions follow by continuity and approximation of $\mathbf a\in\overline\D^3$ by $r\mathbf a$, $0<r<1$.
\end{proof}
The retraction also preserves the supremum norm of scalar and matrix functions pulled back from the tridisc. This observation is the key to transporting the failure of complete contractivity.
\begin{lem}\label{transfer}
Let $K,L$ be compact sets and let $j:L\to K$, $\pi:K\to L$ be restrictions of polynomial maps with $\pi j=\operatorname{id}_L$. If $L$ is a spectral set for a commuting tuple $\mathbf S$, then $K$ is a spectral set for $j(\mathbf S)$. If $L$ is not a complete spectral set for $\mathbf S$, then $K$ is not a complete spectral set for $j(\mathbf S)$.
\end{lem}
\begin{proof}
The polynomial spectral mapping theorem gives $\sigma_T(j(\mathbf S))=j(\sigma_T(\mathbf S))\subset K$. For $r\in\mathcal R(K)$, the composition $r\circ j$ belongs to $\mathcal R(L)$ and the functional calculus gives
\[\|r(j(\mathbf S))\|=\|(r\circ j)(\mathbf S)\|\le\sup_L|r\circ j|\le\sup_K|r|.\]
If $F$ is a matrix rational function on $L$ violating the complete spectral inequality, let $G=F\circ\pi$. Then $G(j(\mathbf S))=F(\mathbf S)$, and $\sup_K\|G\|=\sup_L\|F\|$ because $\pi(K)=L$. The same strict inequality therefore holds on $K$.
\end{proof}
\section{An explicit tridisc obstruction}\label{sec:obstruction}
In this section and the next, the symbols $S_i$ denote the finite-dimensional operators below, rather than the Hardy coordinate multipliers of the preceding sections. We now construct a four-dimensional example directly. The construction is of Parrott type, but the proof below supplies a concrete matrix polynomial witness.
Let $\mathcal H=\C^2\oplus\C^2$ and put
\[
U_1=I_2,\qquad U_2=\begin{pmatrix}1&0\\0&-1\end{pmatrix},\qquad U_3=\begin{pmatrix}0&1\\1&0\end{pmatrix},\qquad S_i=\begin{pmatrix}0&0\\U_i&0\end{pmatrix}.
\]
Then $S_iS_j=0$ for every $i,j$, and $\|S_i\|=1$. Their joint spectrum is $\{0\}$: the tuple is simultaneously strictly triangular and all coordinates are nilpotent.

The scalar spectral inequality follows from the first-order Schwarz estimate on the tridisc. We include the proof to distinguish scalar contractivity from the matrix inequality that fails below.
\begin{prop}\label{scalar}
The closed tridisc is a spectral set for $\mathbf S=(S_1,S_2,S_3)$.
\end{prop}
\begin{proof}
Let $f\in\mathcal R(\overline\D^3)$ with $\|f\|_\infty\le1$, and write $a=f(0)$ and $b_i=\partial_i f(0)$. If $|a|=1$, the maximum modulus principle makes $f$ constant. Otherwise, for any $\boldsymbol\omega\in\T^3$, apply the Schwarz--Pick lemma at zero to $\lambda\mapsto f(\lambda\boldsymbol\omega)$. It gives
\[\left|\sum_i b_i\omega_i\right|\le1-|a|^2.\]
Choosing phases to align the summands yields $\sum_i|b_i|\le1-|a|^2$. Since all products of two $S_i$ vanish, Taylor expansion, or the quotient rule in the rational calculus, gives
\[f(\mathbf S)=\begin{pmatrix}aI_2&0\\C&aI_2\end{pmatrix},\qquad C=\sum_i b_iU_i,\qquad \|C\|\le1-|a|^2.\]
To verify contractivity, put $d=1-|a|^2>0$. The difference $I-f(\mathbf S)^*f(\mathbf S)$ is
\[\begin{pmatrix}dI-C^*C&-aC^*\\-\bar a C&dI\end{pmatrix}.\]
Its Schur complement with respect to the lower diagonal block is $dI-d^{-1}C^*C\ge0$. Hence $\|f(\mathbf S)\|\le1$, proving the claim by scaling.
\end{proof}

To detect the failure of complete contractivity it suffices to use a matrix polynomial of degree one. In contrast to scalar coefficients, the matrix coefficients below exploit the incompatibility of the two noncommuting unitaries.
\begin{prop}\label{matrix}
Let $F(\mathbf z)=z_1I_2+z_2U_2+z_3U_3$. Then
\[\sup_{\mathbf z\in\overline\D^3}\|F(\mathbf z)\|=\sqrt6<3=\|F(\mathbf S)\|.\]
\end{prop}
\begin{proof}
The maximum modulus principle applied to scalar matrix elements reduces the supremum to $\T^3$. Multiplication by a unimodular scalar reduces the expression there to $I+e^{i\alpha}U_2+e^{i\beta}U_3$. Using $U_2U_3=-U_3U_2$, its squared norm is
\[3+2\sqrt{\cos^2\alpha+\cos^2\beta+\sin^2(\beta-\alpha)}.\]
Indeed, the three selfadjoint matrices $U_2,U_3,iU_2U_3$ square to the identity and anticommute pairwise, so the norm of their real linear combination is the Euclidean norm of its coefficients. Put $s=\alpha+\beta$ and $d=\beta-\alpha$. The expression under the square root equals $2+\cos s\cos d-\cos^2d$, which is at most $2+|\cos d|-\cos^2d\le9/4$. Equality is attained at $\alpha=-\pi/6$, $\beta=\pi/6$. This proves the supremum formula.

On the other hand, after reordering the tensor factors, $F(\mathbf S)$ has a single nonzero block $W=\sum_{i=1}^3 U_i\otimes U_i$. For the unit vector $\xi=(e_1\otimes e_1+e_2\otimes e_2)/\sqrt2$, each $U_i\otimes U_i$ fixes $\xi$, since $U_i$ is real orthogonal. Thus $W\xi=3\xi$. The triangle inequality gives $\|W\|\le3$, proving equality.
\end{proof}
\section{Failure of rational dilation on $\GE$}\label{sec:failure}
The polynomial embedding in Proposition~\ref{retract} now turns the preceding tridisc example into a generalized tetrablock contraction. The vanishing of all products of two coordinates makes the resulting seven-tuple particularly simple.
\begin{thm}\label{main}
Rational dilation fails on $\GE$. More precisely, the commuting tuple
\[\mathbf T=(S_1,S_2,S_3,0,0,0,0)\quad\text{on }\C^4\]
has $\GE$ as a spectral set but not as a complete spectral set. It has no commuting normal dilation with joint spectrum in $\GE$.
\end{thm}
\begin{proof}
By the nilpotent product identities, $\mathbf T=j(\mathbf S)$. Proposition~\ref{scalar} and Lemma~\ref{transfer} imply scalar spectrality. Define the matrix polynomial on $\C^7$ by
\[G(\mathbf x)=x_1I_2+x_2U_2+x_3U_3.\]
By Proposition~\ref{retract}, $\sup_{\GE}\|G\|=\sup_{\overline\D^3}\|F\|=\sqrt6$. Yet $\|G(\mathbf T)\|=3$ by Proposition~\ref{matrix}. Thus complete spectrality fails already at matrix size two.

Suppose there were a commuting normal tuple $\mathbf N$ on a Hilbert space $\mathcal K\supset\mathcal H$, with joint spectrum in $\GE$, such that $p(\mathbf T)=P_{\mathcal H}p(\mathbf N)|_{\mathcal H}$ for every polynomial $p$. Applying this entrywise to $G$ and using the joint spectral theorem gives
\[3=\|G(\mathbf T)\|\le\|G(\mathbf N)\|\le\sup_{\GE}\|G\|=\sqrt6,\]
a contradiction. In particular, no rational dilation exists.
\end{proof}
The preceding result rules out normal dilations even when their joint spectra are permitted to lie in the entire closed domain. It therefore also excludes dilations supported on the distinguished boundary.
\begin{cor}
The tuple $\mathbf T$ admits neither a $\GE$-unitary dilation nor a $\GE$-isometric dilation, where a $\GE$-isometry is the restriction of a $\GE$-unitary to a common invariant subspace.
\end{cor}
\begin{proof}
A $\GE$-unitary is a commuting normal tuple with joint spectrum in the distinguished boundary of $\GE$. Such a dilation is excluded by Theorem~\ref{main}. A $\GE$-isometric dilation would extend to a $\GE$-unitary dilation by composing the compression with the invariant-subspace extension, again a contradiction.
\end{proof}
\begin{rem}
The obstruction uses only the first three coordinates. No assertion concerning failure of rational dilation on the ordinary tetrablock is needed. In particular, the proof is independent of the issue discussed by Ball and Sau \cite{BS} concerning a previously proposed necessary condition for tetrablock-isometric dilation. The argument establishes failure of complete contractivity at size two, not merely the failure of a particular dilation model. No claim of priority for the retract argument is made here.
\end{rem}

\end{document}